\documentclass[11pt,a4paper]{article}
\newcommand{\mytitle}{Nonuniqueness of Substitutional Implication}
\usepackage[T1]{fontenc}
\usepackage{amsmath,amsthm,amssymb}
\usepackage{newtxtext,newtxmath}
\usepackage{anyfontsize}
\usepackage{microtype}
\usepackage[margin=28mm,top=25mm,bottom=26mm,headheight=14pt]{geometry}
\usepackage[indent=0pt,skip=0.3\baselineskip plus 1pt minus 1pt]{parskip}
\usepackage{enumitem}
\setlist[enumerate]{label=(\arabic*),leftmargin=1.9em,itemsep=2pt,topsep=3pt}
\setlist[itemize]{leftmargin=1.6em,itemsep=2pt,topsep=3pt}

\usepackage{tikz}
\usetikzlibrary{arrows.meta,calc,positioning,shapes.geometric}
\definecolor{diagramblue}{rgb}{0.14,0.34,0.54}
\tikzset{
    edge/.style={-{Stealth[length=3pt]},semithick},
    point/.style={circle,fill=black,inner sep=1.65pt},
    cluster/.style={draw=diagramblue,fill=diagramblue!7,ellipse,minimum height=7mm,minimum width=15mm},
    highlight/.style={draw=diagramblue,very thick},
    every picture/.style={font=\small}
}

\usepackage[backend=biber,style=numeric,sorting=nyt]{biblatex}
\usepackage{xurl}
\usepackage[colorlinks=true,linkcolor=blue!45!black,citecolor=blue!45!black,urlcolor=blue!45!black]{hyperref}
\hypersetup{pdftitle={\mytitle}}

\newtheorem{theorem}{Theorem}[section]
\newtheorem{lemma}[theorem]{Lemma}
\newtheorem{proposition}[theorem]{Proposition}

\theoremstyle{definition}
\newtheorem{definition}[theorem]{Definition}
\newtheorem{example}[theorem]{Example}

\newcommand{\F}{\mathfrak{F}}
\newcommand{\M}{\mathfrak{M}}
\newcommand{\ML}{\mathsf{ML}}
\newcommand{\IPC}{\mathsf{IPC}}
\newcommand{\Val}{\mathsf{Val}}
\newcommand{\Lang}{\mathcal{L}}
\newcommand{\Prop}{\mathrm{Prop}}
\newcommand{\sem}[1]{\llbracket #1\rrbracket}
\newcommand{\JJ}{\mathcal{J}}
\newcommand{\Idl}{\mathcal{I}}
\newcommand{\dn}{\mathord{\downarrow}}
\newcommand{\supp}{\operatorname{supp}}

\usepackage{fancyhdr}
\title{\bfseries \mytitle}
\author{Jiaxi Feng \& Hexuan Zhang}
\date{}

\begin{document}
\maketitle
\vspace{-1.2em}

\begin{abstract}
    For each nonempty set $S$ of propositional letters, we construct a set of formulas satisfying Friedman's four conditions for substitutional implication and containing exactly the letters in $S$.
    The resulting $2^{\aleph_0}$ solutions agree on all implications.
    This settles Friedman's Problem~41 as originally formulated.
    It remains open whether Medvedev's logic is the only structurally complete intermediate logic with the disjunction property.
    The proof of our main theorem was obtained by GPT-6.3 Astra on December 12, 2026, by adapting Feng and Zhang's proof of the nonuniqueness of substitutional necessity.
\end{abstract}

\section{Introduction}\label{sec:intro}
In Problem~41, \textcite[p.~118]{Friedman1975} asked whether there is more than one set $T$ of propositional formulas satisfying four conditions.
The first three give the usual clauses for $\bot$, $\wedge$, and $\vee$.
The fourth says that $\varphi\to\psi$ belongs to $T$ if and only if every substitution that puts $\varphi$ in $T$ also puts $\psi$ in $T$.
This last condition does not define membership in $T$ by recursion on formulas.
We may substitute formulas of arbitrary complexity, even $\varphi\to\psi$ itself, for the letters in $\varphi$ and $\psi$.

\textcite[Corollary~4 and Theorem~2]{Prucnal1979} showed that Medvedev's logic of finite problems is the largest intermediate logic satisfying all four conditions.
An intermediate logic satisfies the conditions if and only if it is structurally complete and has the disjunction property \cite[\S0]{Wojtylak2004}.
The \textit{Friedman uniqueness problem} asks whether Medvedev's logic is the only such intermediate logic \cite[Problem~6.5]{AlmeidaKnudstorp2026}.

Every intermediate logic is closed under substitution.
Do Friedman's four conditions alone imply this?
If $p\in T$, the substitution $p\mapsto\bot$ takes a member of $T$ outside $T$.
Conversely, every solution containing no letters is closed under substitution (Section~\ref{sec:solutions}).
Can a solution contain a letter?

Since $\top:=\bot\to\bot$ belongs to every solution, the substitution $p\mapsto\bot$ shows that $\top\to p$ belongs to none.
In intuitionistic Kripke models, however, $p$ and $\top\to p$ hold at exactly the same points.
We shall use finite models in which two points have the same successors and yet disagree on $p$.
At the point where $p$ is true, $\top\to p$ fails because the other point is a successor.

We put $\varphi\to\psi$ in $T$ just when it is valid in all these models.
If it fails in some model, we must find a single substitution that puts $\varphi$ in $T$ and leaves $\psi$ outside $T$.
We adapt Fine's construction for substitutional necessity as presented in \textcite[\S4.3.1]{BaconFine2024}.
\textcite[Theorem~4.1]{FengZhang2026} settled the uniqueness part of Friedman's Problem~42 by showing that every truth assignment to the letters has infinitely many extensions satisfying the substitutional clause for necessity.

As in their proof, we replace each letter by a formula describing where it holds in the countermodel.
The two points above agree on every implication, so we use an auxiliary letter to distinguish them.

Our main result is that for each nonempty set $S$ of letters there is a solution $T_S$ containing exactly those letters (Theorem~\ref{thm:main}).
These $2^{\aleph_0}$ solutions agree on all implications.
This settles Problem~41 as originally formulated.
Since no $T_S$ is closed under substitution, our result leaves the Friedman uniqueness problem open.
We also show that a formula belongs to Medvedev's logic if and only if replacing each letter $p$ by $\top\to p$ puts the formula in $T_S$ (Proposition~\ref{prop:med}).

The paper is organized as follows.
Section~\ref{sec:models} states the four conditions and introduces the finite models.
Section~\ref{sec:candidate} defines $T_S$, proves one direction of the fourth condition, and reduces the converse to representing truth at a root.
Sections~\ref{sec:supports} and~\ref{sec:morphism} construct a bounded morphism from each of our frames to the frame of the countermodel.
Section~\ref{sec:substitution} uses these maps to construct the substitution and complete the proof.
Section~\ref{sec:stable} recovers Medvedev's logic.

\section{Substitutions and Finite Models}\label{sec:models}
We first state Friedman's conditions and see what they imply about the letters of a solution.
We then describe the finite models in which we shall test implications.

\subsection{Substitutions and Solutions}\label{sec:solutions}

Let $\Prop=\{p_0,p_1,\ldots\}$ be a countably infinite set of propositional letters.
The formulas of $\Lang$ are generated by
$$\varphi::=p\mid\bot\mid(\varphi\wedge\varphi)\mid(\varphi\vee\varphi)\mid(\varphi\to\varphi),$$
where $p\in\Prop$.
Let $\top:=\bot\to\bot$ and $\neg\varphi:=\varphi\to\bot$.

Every map $\sigma_0:\Prop\to\Lang$ extends uniquely to a \textit{substitution} $\sigma:\Lang\to\Lang$.
When the argument is clear, we write $\sigma\varphi$ for $\sigma(\varphi)$.
The extension is given by $\sigma p:=\sigma_0(p)$, $\sigma\bot:=\bot$, and
$$\sigma(\varphi\circ\psi):=(\sigma\varphi\circ\sigma\psi)\qquad(\circ\in\{\wedge,\vee,\to\}).$$
The replacements are simultaneous.
In particular, a letter may occur in its own replacement.
Friedman's condition for implication quantifies over all these substitutions.

\begin{definition}[Solution]\label{def:solution}
    A set $T\subseteq\Lang$ is a \textit{solution} if the following conditions hold for all $\varphi,\psi\in\Lang$ \cite[p.~118]{Friedman1975}.
    \begin{enumerate}[label=(\roman*)]
        \item
        $\bot\notin T$.
        \item
        $\varphi\wedge\psi\in T$ iff $\varphi\in T$ and $\psi\in T$.
        \item
        $\varphi\vee\psi\in T$ iff $\varphi\in T$ or $\psi\in T$.
        \item
        $\varphi\to\psi\in T$ iff every substitution $\sigma$ satisfies $\sigma\varphi\in T\Rightarrow\sigma\psi\in T$.
    \end{enumerate}
\end{definition}

To test whether a solution $T$ is closed under substitution, consider first an implication in $T$.
Suppose $\varphi\to\psi\in T$ and let $\tau$ be any substitution.
Applying (iv) to each composite $\sigma\circ\tau$, we obtain
$$\forall\sigma\,(\sigma\tau\varphi\in T\Rightarrow\sigma\tau\psi\in T).$$
Hence, $\tau(\varphi\to\psi)\in T$ by (iv).
If $T$ contains no letter, induction on formulas using (i)--(iii) now shows that $T$ is closed under substitution.
Conversely, if $p\in T$, replacing $p$ by $\bot$ shows that $T$ is not closed under substitution.
Thus,
$$T\text{ is closed under substitution}\iff T\cap\Prop=\varnothing.$$

The solutions closed under substitution are precisely the intermediate logics satisfying the four conditions \cite{Jerabek2018}.
Thus, the Friedman uniqueness problem asks whether Medvedev's logic is the only solution containing no letters.

Immediately after stating Problem~41, \textcite[p.~118]{Friedman1975} remarks that $T$ must properly contain the theorems of intuitionistic propositional logic $\IPC$.\footnote{A solution $T$ contains $\IPC$ iff it is closed under substitution \cite[Lemma~1]{Prucnal1979}.}
A solution containing a letter would omit one of these theorems.
By (iv), $\top\in T$.
If $p\in T$, applying (iv) first with $p\mapsto\bot$ and then with the identity substitution gives
$$\top\to p\notin T,\qquad p\to(\top\to p)\notin T.$$
But $p\to(\top\to p)$ is a theorem of $\IPC$.

\subsection{A Model with Two Roots}\label{sec:example}

To represent the difference between $p$ and $\top\to p$ at a point, we need $p$ to be true there and false at some successor.
We therefore retain the usual truth condition for implication and allow the truth of a letter to change along an arrow.

Let $\F=(W,R)$ be a finite reflexive and transitive frame, where $W\ne\varnothing$.
Let $R(x):=\{y\in W\mid xRy\}$ be the set of \textit{successors} of $x$.
A point $x$ is a \textit{root} if $R(x)=W$ and an \textit{endpoint} if $R(x)=\{x\}$.
A set $U\subseteq W$ is \textit{persistent} if $x\in U$ implies $R(x)\subseteq U$.

For the moment a \textit{valuation} is any map $V:\Prop\to\wp(W)$, where $\wp(W)$ is the power set of $W$.
We write $\F,V,x\models\varphi$ if $\varphi$ is true at $x$ under $V$.
A letter $p$ is true at $x$ iff $x\in V(p)$, $\bot$ is false everywhere, and $\wedge$ and $\vee$ are evaluated at each point in the usual way.
For implication we require
$$\F,V,x\models\varphi\to\psi\iff\forall y\in R(x)\,(\F,V,y\models\varphi\Rightarrow\F,V,y\models\psi).$$
Let $\sem{\varphi}^{\F,V}:=\{x\in W\mid\F,V,x\models\varphi\}$.
When $\F$ and $V$ are fixed, we abbreviate $\F,V,x\models\varphi$ to $x\models\varphi$.

In the following example one root witnesses the failure of $\top\to p$ at the other.

\begin{example}\label{ex:five}
    Let $W=\{r,s,u,e_a,e_b\}$ and choose $V$ with $V(p)=\{s,e_a\}$.
    The arrows below give $R$ with loops and some arrows implied by transitivity omitted.
\begin{center}
    \begin{tikzpicture}[x=1cm,y=1cm,font=\small]
        \node[cluster,minimum width=38mm,minimum height=8mm] at (0,0) {};
        \node[point] (r) at (-1.12,0) {};
        \node[point] (s) at (1.12,0) {};
        \node[point] (u) at (0,1.15) {};
        \node[point] (a) at (-1.12,2.25) {};
        \node[point] (b) at (1.12,2.25) {};
        \draw[{Stealth[length=3pt]}-{Stealth[length=3pt]},semithick] (r) -- (s);
        \draw[edge] (r) -- (u);
        \draw[edge] (s) -- (u);
        \draw[edge] (u) -- (a);
        \draw[edge] (u) -- (b);
        \node[below=4mm of r] {$r\not\models p$};
        \node[below=4mm of s] {$s\models p$};
        \node[right=7pt of u] {$u\not\models p$};
        \node[left=3pt of a] {$e_a\models p$};
        \node[right=3pt of b] {$e_b\not\models p$};
    \end{tikzpicture}
\end{center}

    The two roots $r,s$ have the same successors.
    Hence, they agree on every implication.
    But $s\models p$ and $r\not\models p$, so $s\not\models\top\to p$.
\end{example}

The letter $p$ in this example is true at an endpoint accessible from $s$.
We shall require this of every formula true at any point.
It will allow us to decide the truth of a negation by looking only at endpoints.

\subsection{The Frames}\label{sec:frames}

In Example~\ref{ex:five}, the three points $e_a,e_b,u$ can be identified with $\{a\},\{b\},\{a,b\}$, ordered by reverse inclusion.
To distinguish $u$ from the two roots, adjoin an element $d$ above $a$ and $b$.
We can then assign $\{a,b,d\}$ to both roots.
The points are thus described by nonempty downsets, with two points for one of the downsets.

In a partially ordered set $K$, a \textit{downset} is a set $X\subseteq K$ such that $v\in X$ and $u\le v$ imply $u\in X$.
Let $\Idl(K)$ be the set of downsets of $K$ and let $\Idl^+(K):=\Idl(K)\setminus\{\varnothing\}$.
We call $\dn v:=\{u\in K\mid u\le v\}$ the \textit{principal downset} of $v$.

In the general construction a new element $d$ may lie above more than two vertices.
We shall need to restrict the set below $d$ while keeping a specified vertex.
For this reason we adjoin a whole family of elements at each stage.

\begin{definition}[The partially ordered set $K$]\label{def:posets}
    Start with a finite nonempty antichain $K_0=E$.
    Its elements are called \textit{vertices}.
    Fix $m\ge0$.
    For $i=1,\ldots,m$ construct $K_i$ from $K_{i-1}$ as follows.
    \begin{enumerate}
        \item
        Choose a vertex $a_i\in E$, the \textit{anchor} of stage $i$.
        Choose a family $\JJ_i\subseteq\Idl(K_{i-1})$ with $a_i\in J$ and $|J\cap E|\ge2$ for each $J\in\JJ_i$.
        For each $J\in\JJ_i$ require that
        $$L\in\Idl(K_{i-1}),\quad a_i\in L\subseteq J,\quad |L\cap E|\ge2\ \Longrightarrow\ L\in\JJ_i.$$
        \item
        Adjoin a new element $d_{i,J}$ for each $J\in\JJ_i$.
        Keep the old order and put no new element below an old one.
        For each new element define
        \begin{equation}\label{eq:down}
            \dn d_{i,J}:=J\cup\{d_{i,L}\mid L\in\JJ_i,\ L\subseteq J\}.
        \end{equation}
    \end{enumerate}
    Let $K:=K_m$.
\end{definition}

The order within a stage is inclusion of the indexing sets.
Since each $J$ is a downset and $L\subseteq J$ implies $\dn d_{i,L}\subseteq\dn d_{i,J}$, the order is transitive.
Antisymmetry follows from antisymmetry of inclusion and the fact that no new element lies below an old one.
Every nonempty downset contains a vertex.

We can now repeat the construction of Example~\ref{ex:five}.
Each nonempty downset gives one point, and the principal downset of each new element gives a second point.

\begin{definition}[The frame $\F_K$]\label{def:frame}
    The frame $\F_K=(W_K,R_K)$ has the following points and \textit{supports}.
    \begin{itemize}
        \item
        For each $X\in\Idl^+(K)$ there is an \textit{ordinary point} $o_X$ with $\supp(o_X)=X$.
        \item
        For each $d=d_{i,J}\in K\setminus E$ there is a \textit{marked point} $s_d$, also denoted by $s_{i,J}$, with $\supp(s_d)=\dn d$.
    \end{itemize}
    For $x,y\in W_K$, define
    $$xR_Ky\iff\supp(y)\subseteq\supp(x).$$
\end{definition}

The frame $\F_K$ is reflexive and transitive.
Its roots are the points with support $K$, and its endpoints are the points $e_a:=o_{\{a\}}$ with $a\in E$.
For $X=\supp(x)$ we have
$$xR_Ko_Y\iff Y\subseteq X,\qquad xR_Ks_d\iff d\in X.$$
The second equivalence holds because $X$ is a downset.

In Example~\ref{ex:five}, choose $E=\{a,b\}$, $a_1=a$ and $\JJ_1=\{E\}$.
Then $u=o_E$, $r=o_K$ and $s=s_{1,E}$.

\subsection{Admissible Valuations}\label{sec:admissible}

At an ordinary point we require truth of a letter to pass to every successor.
At a marked point we require it to pass to the endpoint of its anchor and to the marked points obtained by restricting its indexing set.

\begin{definition}[Admissibility]\label{def:admissible}
    A set $U\subseteq W_K$ is \textit{admissible} if it satisfies the following conditions.
    \begin{enumerate}[label=(\alph*)]
        \item
        If $o_X\in U$, then $R_K(o_X)\subseteq U$.
        \item
        If $s_{i,J}\in U$, then $e_{a_i}\in U$ and $s_{i,L}\in U$ for every $L\in\JJ_i$ with $L\subseteq J$.
    \end{enumerate}
    A valuation $V$ is \textit{admissible} if $V(p)$ is admissible for every $p\in\Prop$.
\end{definition}

For instance, $\{s,e_a\}$ in Example~\ref{ex:five} is admissible, whereas $\{s\}$ is not.
From now on a \textit{model} is a pair $(\F_K,V)$ with $K$ as in Definition~\ref{def:posets} and $V$ admissible.
Let $\Val$ be the set of formulas true at every point of every such model.

To replace a letter by an arbitrary formula we must check that its truth set satisfies the same two conditions as the value of a letter.
This also gives the promised test for negation.

\begin{lemma}\label{lem:truth}
    Let $(\F_K,V)$ be a model and let $x\in W_K$.
    \begin{enumerate}
        \item
        The truth set of each formula is admissible.
        In particular, $\Val$ is closed under substitution.
        \item
        $x\models\neg\varphi$ iff $e_a\not\models\varphi$ for every $a\in\supp(x)\cap E$.
    \end{enumerate}
\end{lemma}

\begin{proof}
    \begin{enumerate}
        \item
        The empty set is admissible, and unions and intersections of admissible sets are admissible.
        By transitivity the truth set of any implication is persistent, hence admissible.
        Induction on formulas proves the first assertion.
        For any substitution $\sigma$, the valuation $V^\sigma(p):=\sem{\sigma p}^{\F_K,V}$ is therefore admissible.
        Induction on $\varphi$ gives $\sem{\varphi}^{\F_K,V^\sigma}=\sem{\sigma\varphi}^{\F_K,V}$.
        Thus, $\varphi\in\Val$ implies $\sigma\varphi\in\Val$.
        \item
        If $y\models\varphi$, then some endpoint in $R_K(y)$ satisfies $\varphi$ by (1) and Definition~\ref{def:admissible}.
        Since $R_K(y)\subseteq R_K(x)$ whenever $xR_Ky$,
        \begin{align*}
            x\not\models\neg\varphi
            &\iff \exists y\in R_K(x)\,(y\models\varphi)\\
            &\iff \exists a\in\supp(x)\cap E\,(e_a\models\varphi).\qedhere
        \end{align*}
    \end{enumerate}
\end{proof}

We shall use two operations on the underlying partially ordered sets.
One restricts a model to the successors of a point.
The other lets us put finitely many models into a single frame.

\begin{lemma}\label{lem:components}
    Let $K$ be as in Definition~\ref{def:posets}.
    \begin{enumerate}
        \item
        If $X\in\Idl^+(K)$, then $X$ is a partially ordered set of the form in Definition~\ref{def:posets}.
        The frame $\F_X$ is the subframe of $\F_K$ generated by $o_X$.
        Restricting a model to $\F_X$ preserves truth at every point of $\F_X$.
        \item
        If $P_1,\ldots,P_k$ are partially ordered sets of this form and $k\ge1$, so is their disjoint union.
        Each component is a downset of the union.
    \end{enumerate}
\end{lemma}

\begin{proof}
    \begin{enumerate}
        \item
        Start with $E\cap X$ and keep at stage $i$ precisely those $J$ for which $d_{i,J}\in X$.
        By \eqref{eq:down}, $J\subseteq X\cap K_{i-1}$ for each such $J$, and all required restrictions remain.
        A downset of $X\cap K_{i-1}$ is a downset of $K_{i-1}$.
        Thus, omitting empty stages and renumbering the rest gives $X$.
        In particular, the domain of $\F_X$ is $\{y\in W_K\mid\supp(y)\subseteq X\}=R_K(o_X)$.
        At each such point all successors remain, so admissibility is preserved and truth is unchanged by induction on formulas.
        \item
        Take the disjoint union of the vertex sets and carry out the stages of each component in turn.
        Every $J$ used in a component is still a downset, and any $L\subseteq J$ lies in the same component.
        Hence, \eqref{eq:down} leaves the components pairwise incomparable.
        \qedhere
    \end{enumerate}
\end{proof}

\section{The Candidate Solutions}\label{sec:candidate}
We now return to the question whether a solution can contain a letter.
We shall prescribe which letters belong to $T$ and use $\Val$ to decide which implications belong to $T$, independently of that choice.

\begin{theorem}[Main theorem]\label{thm:main}
    For each nonempty $S\subseteq\Prop$ there is a solution $T_S$ with $T_S\cap\Prop=S$.
    The sets $T_S$ can be chosen to agree on all implications.
    In particular, there are exactly $2^{\aleph_0}$ solutions.
\end{theorem}

Fix $\varnothing\ne S\subseteq\Prop$.
Let $v_S(\bot):=0$ and let $v_S(p):=1$ if $p\in S$ and $0$ otherwise.
Extend $v_S$ to $\Lang$ by taking the minimum for $\wedge$, the maximum for $\vee$, and using the following clause for implication.
\begin{equation}\label{eq:v}
    v_S(\varphi\to\psi)=1\iff(\varphi\to\psi)\in\Val.
\end{equation}
The set $\Val$ was defined without reference to $v_S$.
Hence, these clauses define $v_S$ by recursion on formulas.
Let $T_S:=\{\varphi\in\Lang\mid v_S(\varphi)=1\}$.

\begin{proof}[Proof Outline]
    Conditions (i)--(iii) of Definition~\ref{def:solution} hold by construction.
    By \eqref{eq:v}, condition (iv) amounts to
    $$(\varphi\to\psi)\in\Val\iff\forall\sigma\,(v_S(\sigma\varphi)=1\Rightarrow v_S(\sigma\psi)=1).$$
    \begin{description}
        \item[$(\Rightarrow)$]
        By Lemma~\ref{lem:truth}(1), $\sigma\varphi\to\sigma\psi\in\Val$.
        We need a single point at which the truth values of $\sigma\varphi$ and $\sigma\psi$ are their values under $v_S$.
        \item[$(\Leftarrow)$]
        Suppose $(\varphi\to\psi)\notin\Val$.
        Some point satisfies $\varphi$ and falsifies $\psi$.
        We need a single substitution $\sigma$ for which $v_S(\sigma\varphi)=1$ and $v_S(\sigma\psi)=0$.
        \qedhere
    \end{description}
\end{proof}

\subsection{Realizing Finitely Many Truth Values}\label{sec:agreement}

To make $\alpha\to\beta$ false at a root, we need a successor at which $\alpha$ is true and $\beta$ is false.
We can do this for several implications at once by placing their countermodels in disjoint generated subframes.\footnote{For the corresponding argument for necessity, see \textcite[proof of Lemma~4.6 and n.~5]{FengZhang2026}.}

\begin{lemma}\label{lem:agreement}
    For each finite $\Gamma\subseteq\Lang$ there are a model $(\F_K,V)$ and a root $x$ such that
    $$\F_K,V,x\models\varphi\iff v_S(\varphi)=1\qquad(\varphi\in\Gamma).$$
\end{lemma}

\begin{proof}
    List the distinct implicational subformulas of members of $\Gamma$ that do not belong to $\Val$ as $\alpha_1\to\beta_1,\ldots,\alpha_k\to\beta_k$.
    For each $j$ choose a model $(\F_{P_j},V_j)$ and a point $y_j$ with
    $$\F_{P_j},V_j,y_j\models\alpha_j,\qquad\F_{P_j},V_j,y_j\not\models\beta_j.$$

    By Lemma~\ref{lem:components}, we may form the disjoint union of the $P_j$ and a new isolated vertex $a$.
    If $k=0$, add one more isolated vertex.
    Denote this union by $D$.
    Add one final stage $b$ with anchor $a$ and with
    $$\JJ_b:=\{J\in\Idl(D)\mid a\in J\text{ and }J\text{ contains at least two vertices}\}.$$
    Let $K$ be the resulting partially ordered set.
    Since $D\in\JJ_b$, \eqref{eq:down} gives $\dn d_{b,D}=K$.
    Hence, $x:=s_{b,D}$ is a root of $\F_K$.

    Let $U:=\{e_a\}\cup\{s_{b,J}\mid J\in\JJ_b\}$.
    Identifying each $\F_{P_j}$ with its copy in $\F_K$, define
    $$V(p):=\begin{cases}
        \displaystyle U\cup\bigcup_{j=1}^k V_j(p) & \text{if }p\in S,\\
        \displaystyle\bigcup_{j=1}^k V_j(p) & \text{if }p\notin S.
    \end{cases}$$
    The set $U$ is admissible by Definition~\ref{def:admissible}.
    Each $V_j(p)$ is admissible in $\F_K$ since its component contains all successors of its points.
    Thus, $V$ is admissible.
    The components are disjoint from one another and from $U$, so $V$ restricts to $V_j$ on $\F_{P_j}$ and $x\in V(p)$ iff $p\in S$.

    By Lemma~\ref{lem:components}(1), each $y_j$ still satisfies $\alpha_j$ and falsifies $\beta_j$.
    Since $xR_Ky_j$, we have $x\not\models\alpha_j\to\beta_j$.
    Every implication in $\Val$ holds at $x$.
    Thus, truth at $x$ agrees with $v_S$ on all letters and all implicational subformulas in question.
    The clauses for $\bot,\wedge,\vee$ give agreement on every member of $\Gamma$.
\end{proof}

Suppose $(\varphi\to\psi)\in\Val$ and fix a substitution $\sigma$.
Let $(\F_K,V)$ and $x$ be given by Lemma~\ref{lem:agreement} for $\Gamma=\{\sigma\varphi,\sigma\psi\}$.
By Lemma~\ref{lem:truth}(1), $(\sigma\varphi\to\sigma\psi)\in\Val$.
Hence,
\begin{align*}
    v_S(\sigma\varphi)=1 &\Rightarrow \F_K,V,x\models\sigma\varphi\\
    &\Rightarrow \F_K,V,x\models\sigma\psi &&\text{since }xR_Kx\\
    &\Rightarrow v_S(\sigma\psi)=1.
\end{align*}
This proves the forward direction of (iv).

\subsection{From a Countermodel to a Substitution}\label{sec:reduction}

For the converse, let $(\varphi\to\psi)\notin\Val$.
Choose a model and a point $x$ satisfying $\varphi$ and falsifying $\psi$.
By Lemma~\ref{lem:components}(1), restriction to the subframe generated by $x$ preserves these two facts and makes $x$ a root.
In the proof for necessity, the substitution need only make a given formula false \cite[Lemma~5.1]{FengZhang2026}.
Here we need a single substitution making $\varphi$ true and $\psi$ false under $v_S$.
In fact, we shall find one that preserves the truth value of every formula at the chosen root.

\begin{lemma}[Representation at a root]\label{lem:representation}
    For every model $(\F_K,V)$ and every root $x$ of $\F_K$ there is a substitution $\sigma$ such that
    $$v_S(\sigma\varphi)=1\iff\F_K,V,x\models\varphi\qquad(\varphi\in\Lang).$$
\end{lemma}

\begin{proof}[Proof Outline]
    Fix the \textit{target model} $(\F_K,V)$ and its root $x$.
    For every admissible set $U\subseteq W_K$ we shall construct a formula $\theta_U$ and then let $\sigma p:=\theta_{V(p)}$.

    To see why we need other models, consider an implication $\alpha\to\beta$.
    By \eqref{eq:v}, $v_S(\sigma(\alpha\to\beta))=1$ iff $\sigma(\alpha\to\beta)$ holds at every point of every model.
    Thus, we must compare the target with an arbitrary \textit{source model} $(\F_P,V')$.
    We shall do this in three steps.
    \begin{enumerate}
        \item
        For each source model construct a map $h:W_P\to W_K$ satisfying
        $$h[R_P(w)]=R_K(h(w))\qquad(w\in W_P).$$
        Such a map is called a \textit{bounded morphism}.
        The equality allows us to test an implication at $h(w)$ by considering the successors of $w$.
        \item
        Find one source model for which $h$ is onto.
        This ensures that a failure at any target point can be witnessed in some source model.
        \item
        For each admissible $U\subseteq W_K$ find a single formula $\theta_U$ satisfying, for every source model,
        $$\sem{\theta_U}^{\F_P,V'}=h^{-1}(U),\qquad v_S(\theta_U)=1\iff x\in U.$$
        The first condition lets us compare a replacement with the original letter at corresponding points.
        The second gives the required value of the replacement under $v_S$.
        \qedhere
    \end{enumerate}
\end{proof}

Fix the target $(\F_K,V)$ and the root $x$ of Lemma~\ref{lem:representation} for Sections~\ref{sec:supports}--\ref{sec:substitution}.
We shall choose the formulas $\theta_U$ independently of the source model $(\F_P,V')$.
The map $h$ may vary with the source model.

\section{Formulas for the Supports}\label{sec:supports}
We first determine the support of $h(w)$.
Two source points with the same support have the same successors.
A bounded morphism must therefore send them to points with the same successors.
Since these points can reach each other, they have the same support.
Thus, we can determine the support of $h(w)$ before deciding whether $h(w)$ is ordinary or marked.

For each $u\in K$ we shall construct an implication $\mu_u$ to express that $u$ is absent from the support of the image.
Why express absence?
To show that $u$ is present we then need only find one successor at which the antecedent of $\mu_u$ holds and its consequent fails.

Omit empty stages of $K$ and denote the remaining stages by $1,\ldots,m$ in order.
If $x$ is marked, then $m\ge1$ and $x=s_{m,K_{m-1}}$.
Indeed, $\supp(x)=K$, so \eqref{eq:down} forces the stage to be the last one and its indexing set to contain all of $K_{m-1}$.

\subsection{Colors of Endpoints}\label{sec:colors}

We begin with the vertices of $K$.
We shall give each source endpoint a color in $E$ and include a vertex $a$ in the support of $h(w)$ iff $w$ accesses an endpoint of color $a$.
One restriction on the colors comes from Definition~\ref{def:admissible}(b).
If we use a marked source point to represent a point of stage $i$, we want the endpoint of its anchor to have color $a_i$.

Choose distinct letters $q_1,\ldots,q_m,q_*$, taking $q_m\in S$ if $x$ is marked.
These letters may occur in the formulas to which we apply $\sigma$, since substitution is simultaneous.
Let $\gamma:=\top$ if $x$ is marked and $\gamma:=\neg q_*$ if $x$ is ordinary.
For $1\le i\le m$ define
$$\eta_i:=\gamma\wedge q_i\wedge\bigwedge_{i<j\le m}\neg q_j.$$
An empty conjunction denotes $\top$ and an empty disjunction denotes $\bot$.
The choice of $\gamma$ ensures that $v_S(\gamma)=0$ when $x$ is ordinary and $v_S(\gamma)=1$ when $x$ is marked.
Indeed, $\neg q_*$ fails in a one-point model with $q_*$ true.
We shall use this distinction in Lemma~\ref{lem:root}.
The last conjunct of $\eta_i$ ensures that if a point satisfies $\eta_i$, none of its successors satisfies $q_j$ for $j>i$.
By reflexivity, at most one $\eta_i$ can hold at a point.

An endpoint satisfying $\eta_i$ is to have color $a_i$.
To allow any color at the remaining endpoints, choose $k\ge1$ with $2^k\ge|E|$ and distinct additional letters $t_1,\ldots,t_k$.
Partition $\{0,1\}^k$ into nonempty sets $A_a$ indexed by $a\in E$.
For $\vec u=(u_1,\ldots,u_k)\in\{0,1\}^k$ let
$$\delta_{\vec u}:=\bigwedge_{u_j=1}t_j\wedge\bigwedge_{u_j=0}\neg t_j.$$
At an endpoint, negation is classical.
Thus, $\delta_{\vec u}$ holds there exactly when the truth values of $t_1,\ldots,t_k$ are $u_1,\ldots,u_k$.
The formula for color $a$ is
$$\chi_a:=\bigvee_{a_i=a}\eta_i\ \vee\ \left(\bigwedge_{i=1}^m\neg\eta_i\wedge\bigvee_{\vec u\in A_a}\delta_{\vec u}\right).$$

Fix a source model $(\F_P,V')$.
Use $E'$, $a'_b$, $\JJ'_b$, and $d'_{b,D}$ for its vertices, anchors, families of downsets, and new elements, respectively.
We use primes also for its points, as in $o'_X$, $e'_c$, and $s'_d$.
When no model is displayed, satisfaction in Sections~\ref{sec:supports} and~\ref{sec:morphism} refers to this source.

Each endpoint $e'_c$ satisfies exactly one $\chi_a$.
Let $\kappa(c):=a$ for this $a$, and define
$$H_0(X):=\{\kappa(c)\mid c\in X\cap E'\}\qquad(X\in\Idl^+(P)).$$
For $a\in E$ let $\mu_a:=\neg\chi_a$.
If $\supp(w)=X$, Lemma~\ref{lem:truth}(2) gives
$$w\models\mu_a\iff a\notin H_0(X).$$

If an ordinary point satisfies $\eta_i$, so does every endpoint it can reach.
For a marked point, admissibility guarantees this only for the endpoint of its anchor.

\begin{lemma}\label{lem:colors}
    Let $1\le i\le m$.
    \begin{enumerate}
        \item
        If $o'_X\models\eta_i$, then $H_0(X)=\{a_i\}$.
        \item
        If $s'_{b,D}\models\eta_i$, then $\kappa(a'_b)=a_i$.
    \end{enumerate}
\end{lemma}

\begin{proof}
    The truth set of $\eta_i$ is admissible by Lemma~\ref{lem:truth}(1).
    In (1), every $e'_c$ with $c\in X\cap E'$ satisfies $\eta_i$.
    In (2), $e'_{a'_b}$ satisfies $\eta_i$.
    In either case each indicated endpoint has color $a_i$ by the definition of $\chi_{a_i}$.
\end{proof}

\subsection{The Other Elements of a Support}\label{sec:absence}

Suppose $w\models\eta_i$ and $w$ accesses endpoints of at least two colors.
By Lemma~\ref{lem:colors}, $w$ must be marked.
To decide whether we can map it to a point of stage $i$, we must also check which elements of $K_{i-1}$ have already been included.

Suppose the formulas $\mu_u$ have been defined for all $u\in K_{i-1}$.
For $J\subseteq K_{i-1}$ let
$$C_{i-1}(J):=\bigwedge_{u\in K_{i-1}\setminus J}\mu_u.$$
This formula requires every element of $K_{i-1}$ outside $J$ to be absent.
To require that the elements already present lie in some member of $\JJ_i$, define
$$\xi_i:=\eta_i\wedge\bigvee_{J\in\JJ_i}C_{i-1}(J).$$
For $L\in\JJ_i$, we want $d_{i,L}$ to be present precisely when some successor satisfies $\xi_i$ and every element of $L$ is present there.
Thus, the formula for its absence is
\begin{equation}\label{eq:mu}
    \mu_{d_{i,L}}:=\xi_i\to\bigvee_{u\in L}\mu_u.
\end{equation}
Since $L\subseteq K_{i-1}$, this completes the recursion.

All the $\mu_u$ are implications.
Their truth values therefore depend only on the support of the point at which they are evaluated.
For $X\in\Idl^+(P)$ and $0\le i\le m$ define
$$H_i(X):=\{u\in K_i\mid o'_X\not\models\mu_u\}.$$
For $i=0$ this is exactly the set of colors defined above.
Let $H:=H_m$.
We have $H_i(X)=H(X)\cap K_i$, and for $\supp(w)=X$,
\begin{equation}\label{eq:absence}
    w\models\mu_u\iff u\notin H(X)\qquad(u\in K).
\end{equation}
In particular, $w\models C_{i-1}(J)$ iff $H_{i-1}(X)\subseteq J$.
Also, $X\subseteq Y$ implies $H(X)\subseteq H(Y)$, since a witness to the failure of $\mu_u$ at $o'_X$ is accessible from $o'_Y$.

For $H(X)$ to be a support it must be a downset.
To verify this, we identify the witnesses to the failure of \eqref{eq:mu}.
For a source element $d\in P\setminus E'$ we say that $d$ is \textit{active at stage $i$} if
$$s'_d\models\xi_i\quad\text{and}\quad |H_0(\dn d)|\ge2.$$
At most one stage has this property.
For such a $d$ let $J_d:=H_{i-1}(\dn d)$.

\begin{lemma}\label{lem:absence}
    The map $H$ sends nonempty downsets of $P$ to nonempty downsets of $K$ and preserves finite nonempty unions.
    More precisely, for $X\in\Idl^+(P)$ and $1\le i\le m$ the following hold.
    \begin{enumerate}
        \item
        For every $d\in P\setminus E'$ active at $i$, $J_d\in\JJ_i$.
        \item
        For $L\in\JJ_i$,
        $$d_{i,L}\in H(X)\iff\exists d\in X\setminus E'\,(d\text{ is active at }i\ \wedge\ L\subseteq J_d).$$
        \item
        $H_i(X)$ is a nonempty downset of $K_i$.
    \end{enumerate}
\end{lemma}

\begin{proof}
    We proceed by induction on $i$.
    The initial set $H_0(X)$ is a nonempty subset of the antichain $E$, hence a downset.
    Also, $H_0$ preserves unions by definition.
    Suppose $H_{i-1}(Y)$ is a nonempty downset of $K_{i-1}$ for every $Y\in\Idl^+(P)$.
    \begin{enumerate}
        \item
        Suppose $d=d'_{b,D}$ is active at $i$.
        By the induction hypothesis, $J_d$ is a downset of $K_{i-1}$.
        By Lemma~\ref{lem:colors}(2), $a_i=\kappa(a'_b)\in J_d$.
        Moreover, $|J_d\cap E|=|H_0(\dn d)|\ge2$.
        Since $s'_d\models\xi_i$, some $J\in\JJ_i$ contains $J_d$.
        Definition~\ref{def:posets}(1) gives $J_d\in\JJ_i$.

        \item
        By \eqref{eq:mu} and \eqref{eq:absence},
        \begin{align*}
            d_{i,L}\in H(X)
            &\iff o'_X\not\models\mu_{d_{i,L}}\\
            &\iff \exists y\in R_P(o'_X)\,
                (y\models\xi_i\ \wedge\ L\subseteq H_{i-1}(\supp(y)))\\
            &\iff \exists d\in X\setminus E'\,
                (d\text{ is active at }i\ \wedge\ L\subseteq J_d).
        \end{align*}
        For the last equivalence, $L$ contains at least two vertices.
        Hence, Lemma~\ref{lem:colors}(1) excludes an ordinary witness $y$.
        A marked point $s'_d$ belongs to $R_P(o'_X)$ iff $d\in X$.

        \item
        If $d_{i,L}\in H_i(X)$, choose $d$ as in (2).
        Since $\dn d\subseteq X$,
        $$L\subseteq J_d=H_{i-1}(\dn d)\subseteq H_{i-1}(X).$$
        For $L'\in\JJ_i$ with $L'\subseteq L$, the same $d$ witnesses $d_{i,L'}\in H_i(X)$.
        By \eqref{eq:down}, $\dn d_{i,L}\subseteq H_i(X)$.
        The same inclusion for elements of $H_{i-1}(X)$ follows from the induction hypothesis, since no later element lies below an earlier one.
    \end{enumerate}
    To finish the proof, observe that in (2) a witness $d$ belongs to $X_1\cup X_2$ iff it belongs to at least one of $X_1,X_2$.
    Thus, $H(X_1\cup X_2)=H(X_1)\cup H(X_2)$, as required.
\end{proof}

\section{A Bounded Morphism}\label{sec:morphism}
By Lemma~\ref{lem:absence}, $H(X)$ is a nonempty downset of $K$ for every $X\in\Idl^+(P)$.
Thus, we can map $o'_X$ to $o_{H(X)}$.
For $d$ active at $i$ we want to map $s'_d$ to $s_{i,J_d}$.
This requires $H(\dn d)=\dn d_{i,J_d}$.

\subsection{Choosing the Image of a Point}\label{sec:map}

Let $d=d'_{b,D}$ be active at stage $i$.
The set $J_d$ records the part of $H(\dn d)$ in $K_{i-1}$.
We first show that this part is already determined by $D$.

\begin{lemma}\label{lem:principal}
    If $d=d'_{b,D}$ is active at $i$, then $J_d=H_{i-1}(D)$ and $H(\dn d)=\dn d_{i,J_d}$.
\end{lemma}

\begin{proof}
    By \eqref{eq:down}, each element of $(\dn d)\setminus D$ has the form $d'=d'_{b,D'}$ with $D'\subseteq D$.
    Since $s'_d\models\xi_i$, admissibility gives $s'_{d'}\models\xi_i$.
    Hence, none of these elements is active at a stage other than $i$.
    Removing them changes neither the vertices nor the witnesses in Lemma~\ref{lem:absence}(2) for stages below $i$.
    Thus, $J_d=H_{i-1}(\dn d)=H_{i-1}(D)$.

    Since $s'_d\models\eta_i$, no successor of $s'_d$ satisfies $q_j$ for $j>i$.
    Consequently, no element of $\dn d$ is active at a later stage.
    If $e\in\dn d$ is active at $i$, then $J_e\subseteq J_d$ by monotonicity.
    As $d$ itself is active at $i$, Lemma~\ref{lem:absence}(2) gives
    \begin{align*}
        H(\dn d)
        &=J_d\cup\{d_{i,L}\mid L\in\JJ_i,\ L\subseteq J_d\}\\
        &=\dn d_{i,J_d}.
    \end{align*}
\end{proof}

We can now define $h:W_P\to W_K$ by
$$h(w):=\begin{cases}
    s_{i,J_d} & \text{if }w=s'_d\text{ and }d\text{ is active at }i,\\
    o_{H(\supp(w))} & \text{otherwise.}
\end{cases}$$
Lemma~\ref{lem:principal} gives $\supp(h(w))=H(\supp(w))$ in both cases.
Since $H$ is monotone,
$$wR_Pv\ \Longrightarrow\ H(\supp(v))\subseteq H(\supp(w))\ \Longrightarrow\ h(w)R_Kh(v).$$
Thus, $h[R_P(w)]\subseteq R_K(h(w))$.

\subsection{Finding a Preimage of Each Successor}\label{sec:lift}

For the reverse inclusion, consider first a marked successor $s_{i,L}$ of $h(w)$.
Let $X:=\supp(w)$, so $d_{i,L}\in H(X)$.
Lemma~\ref{lem:absence}(2) gives an active $d=d'_{b,D}\in X$ with $L\subseteq J_d$.
The point $s'_d$ maps to $s_{i,J_d}$, which may differ from $s_{i,L}$.
We must find a restriction $D'\subseteq D$ for which $H_{i-1}(D')=L$ and $D'\in\JJ'_b$.

The first condition need not imply the second.
Even at the first stage, choosing a preimage of each color in $L$ may leave out the anchor.

\begin{example}\label{ex:anchor}
    Let $E=\{a,b,c\}$ and $E'=\{u,v,w,z\}$.
    Use one stage in each partially ordered set, with anchors $a$ and $u$, respectively, and include all permitted indexing sets.
    Choose $x=s_{1,E}$ as the target root.
    Make $q_1$ true precisely at $e'_u$ and all marked source points.
    Choose the other letters so that
    $$\kappa(u)=\kappa(v)=a,\qquad\kappa(w)=b,\qquad\kappa(z)=c.$$
    This is possible since $q_1$ is false at $e'_v,e'_w,e'_z$.
    Since $E\in\JJ_1$, every marked source point satisfies $\xi_1$.
    The arrows indicate the colors of the vertices.

\begin{center}
    \begin{tikzpicture}[x=1cm,y=1cm,font=\small]
        \draw[diagramblue,fill=diagramblue!5,dashed,rounded corners=4pt]
            (-2.7,-.35) rectangle (1.15,.62);
        \draw[diagramblue,fill=diagramblue!5,dashed,rounded corners=4pt]
            (-2.1,1.26) rectangle (1.15,2.23);
        \node[diagramblue,left] at (-2.73,.13) {$D'$};
        \node[diagramblue,left] at (-2.13,1.76) {$L$};
        \node[point,label=below:$u$] (u) at (-2.25,.26) {};
        \node[point,label=below:$v$] (v) at (-.75,.26) {};
        \node[point,label=below:$w$] (w) at (.75,.26) {};
        \node[point,label=below:$z$] (z) at (2.25,.26) {};
        \node[point,label=above:$a$] (a) at (-1.5,1.62) {};
        \node[point,label=above:$b$] (b) at (.75,1.62) {};
        \node[point,label=above:$c$] (c) at (2.25,1.62) {};
        \draw[edge] (u) -- (a);
        \draw[edge] (v) -- (a);
        \draw[edge] (w) -- (b);
        \draw[edge] (z) -- (c);
        \node at (3.05,.95) {$\kappa$};
        \draw[edge] (2.8,.4) -- (2.8,1.5);
        \node at (2.8,1.84) {$E$};
        \node at (2.8,.04) {$E'$};
    \end{tikzpicture}
\end{center}

    Let $L=\{a,b\}$.
    We have $H_0(\{v,w\})=L$, but $\{v,w\}\notin\JJ'_1$ because it omits $u$.
    Adding $u$ preserves the set of colors.
    Thus, $D':=\{u,v,w\}\in\JJ'_1$ and $H_0(D')=L$.
    Hence, $h(s'_{1,D'})=s_{1,L}$.
\end{example}

In later stages $L$ can itself contain elements adjoined at earlier stages.
We use induction to find a preimage for each of them before adding the anchor.

\begin{lemma}\label{lem:lift}
    Let $X\in\Idl^+(P)$ and $u\in H(X)$.
    There is a $v\in X$ such that $H(\dn v)=\dn u$.
    If $u=d_{i,L}$, we may choose $v$ active at $i$ with $h(s'_v)=s_{i,L}$.
\end{lemma}

\begin{proof}
    We use induction on the stage of $u$, proving the assertion for all $X$ at once.
    If $u\in E$, choose $v\in X\cap E'$ with $\kappa(v)=u$.
    Then $H(\dn v)=\{u\}=\dn u$.

    Let $u=d_{i,L}$ and suppose the assertion holds for every $t\in K_{i-1}$.
    By Lemmas~\ref{lem:absence}(2) and~\ref{lem:principal}, there is a $d=d'_{b,D}\in X$ active at $i$ with
    $$L\subseteq J_d=H_{i-1}(D)\subseteq H(D).$$
    For each $t\in L$, apply the induction hypothesis with $D$ in place of $X$.
    Choose $v_t\in D$ with $H(\dn v_t)=\dn t$ and let
    $$D':=\{a'_b\}\cup\bigcup_{t\in L}\dn v_t.$$

    Since $D$ is a downset containing $a'_b$, we have $D'\in\Idl(D)$.
    By Lemma~\ref{lem:colors}(2), $\kappa(a'_b)=a_i$.
    Hence,
    \begin{align*}
        H(D')
        &=H(\{a'_b\})\cup\bigcup_{t\in L}H(\dn v_t) &&\text{by Lemma~\ref{lem:absence}}\\
        &=\{a_i\}\cup\bigcup_{t\in L}\dn t &&\text{by the choice of the }v_t\\
        &=L &&\text{since }a_i\in L\text{ and }L\in\Idl(K).
    \end{align*}
    In particular, $|D'\cap E'|\ge|H_0(D')|=|L\cap E|\ge2$.
    Thus, $D'\in\JJ'_b$ by Definition~\ref{def:posets}(1).

    Let $v:=d'_{b,D'}$.
    Then $v\le d$, so $v\in X$.
    Since $\xi_i$ has an admissible truth set, $s'_d\models\xi_i$ implies $s'_v\models\xi_i$.
    Since $H_0(\dn v)=H_0(D')$ contains at least two colors, $v$ is active at $i$.
    Lemma~\ref{lem:principal} now gives
    $$J_v=H_{i-1}(D')=L,\qquad H(\dn v)=\dn d_{i,L}=\dn u.$$
    By definition, $h(s'_v)=s_{i,L}$.
\end{proof}

Every downset is the union of the principal downsets of its elements.
Since $H$ preserves unions, we can now pass from one element of a support to the entire support.

\begin{proposition}\label{prop:bounded}
    For every source model $(\F_P,V')$ and every $w\in W_P$,
    $$h[R_P(w)]=R_K(h(w)).$$
\end{proposition}

\begin{proof}
    The inclusion from left to right was proved in Section~\ref{sec:map}.
    Let $X=\supp(w)$ and $y\in R_K(h(w))$.
    Then $\supp(y)\subseteq H(X)$.

    If $y=s_{i,L}$, then $d_{i,L}\in H(X)$.
    Lemma~\ref{lem:lift} gives $v\in X\setminus E'$ with $h(s'_v)=y$.
    Since $v\in X$, we have $wR_Ps'_v$.

    If $y=o_Y$, choose for each $u\in Y$ a $v_u\in X$ as in Lemma~\ref{lem:lift}.
    Let $X':=\bigcup_{u\in Y}\dn v_u$.
    Then $X'\subseteq X$ and
    $$H(X')=\bigcup_{u\in Y}H(\dn v_u)=\bigcup_{u\in Y}\dn u=Y.$$
    Hence, $wR_Po'_{X'}$ and $h(o'_{X'})=y$.
\end{proof}

\subsection{A Map onto the Target}\label{sec:onto}

The map $h$ need not be onto.
For example, if all the source endpoints have the same color, $h$ maps every point to a single endpoint.
To detect a failure anywhere in the target, we need just one source model for which $h$ is onto.
By Proposition~\ref{prop:bounded}, it suffices to map a root to a root, so we seek a model with $H(P)=K$.

\begin{lemma}\label{lem:onto}
    For each $Y\in\Idl^+(K)$ there is a source model $(\F_P,V')$ with $H(P)=Y$.
    In particular, some source model satisfies $h[W_P]=W_K$.
\end{lemma}

\begin{proof}
    Let $\ell(Y):=\min\{i\mid 0\le i\le m,\ Y\subseteq K_i\}$.
    We use induction on $|Y|$, requiring also that $q_*$ and every $q_j$ with $j>\ell(Y)$ be false everywhere.
    This leaves $q_j$ available when we come to stage $j$.

    If $|Y|=1$, then $Y=\{a\}$ for a vertex $a$.
    Use a single source vertex.
    Make $q_*$ and all the $q_j$ false and choose the values of $t_1,\ldots,t_k$ from $A_a$.
    The only endpoint has color $a$, so $H(P)=\{a\}$.

    Let $M$ be the set of maximal elements of $Y$.
    If $|M|\ge2$, then $Y=\bigcup_{u\in M}\dn u$, with $\dn u\subsetneq Y$ for each $u\in M$.
    By induction choose a source with underlying partially ordered set $P^u$ for each $\dn u$.
    Form their disjoint union $P$ as in Lemma~\ref{lem:components}.
    Keep the given valuations on the components and make all letters false at the remaining points, which are ordinary.
    Truth of each $\mu_t$ on a component is unchanged.
    Thus,
    $$H(P)=\bigcup_{u\in M}H(P^u)=\bigcup_{u\in M}\dn u=Y.$$
    The additional requirement holds since $\ell(\dn u)\le\ell(Y)$.

    It remains to consider $Y=\dn d_{i,J}$.
    Since $J\subsetneq Y$ and $\ell(J)<i$, choose by induction a source with underlying set $Q$ such that $H(Q)=J$ and $q_*,q_i,\ldots,q_m$ are false everywhere.
    We need an endpoint of color $a_i$ at which $q_i$ is true.
    To leave the valuation on $\F_Q$ unchanged, adjoin a fresh isolated vertex $c$ and let $D:=Q\cup\{c\}$.
    Add a final stage $b$ with anchor $c$ and all permitted downsets of $D$.
    In particular, $D\in\JJ'_b$.
    Let $d:=d'_{b,D}$, so the resulting partially ordered set is $P=\dn d$.

    Keep the valuation on $\F_Q$.
    Make $q_i$ the only true letter at $e'_c$ and at every new marked point.
    Make all letters false at the remaining new ordinary points.
    This valuation is admissible by Definition~\ref{def:admissible}, and $q_*$ and all $q_j$ with $j>i$ are false everywhere.
    Hence, $\eta_i$ holds at $e'_c$ and at all the new marked points.
    It follows that $\kappa(c)=a_i$ and no element of $P\setminus D$ is active at any stage other than $i$.

    Consequently, by Lemma~\ref{lem:absence}(2) and preservation of truth on $\F_Q$,
    \begin{align*}
        H_{i-1}(\dn d)
        &=H_{i-1}(D)\\
        &=H_{i-1}(Q)\cup H_{i-1}(\{c\})\\
        &=J\cup\{a_i\}=J.
    \end{align*}
    Thus, $s'_d\models C_{i-1}(J)$ and $s'_d\models\xi_i$.
    Since $|H_0(\dn d)|=|J\cap E|\ge2$, $d$ is active at $i$.
    By Lemma~\ref{lem:principal}, $H(P)=\dn d_{i,J}=Y$.

    Taking $Y=K$, we obtain $h(o'_P)=o_K$.
    Proposition~\ref{prop:bounded} gives $h[W_P]=h[R_P(o'_P)]=R_K(o_K)=W_K$.
\end{proof}

\section{The Substitution}\label{sec:substitution}
For each admissible $U\subseteq W_K$ we now construct a single formula $\theta_U$ describing $h^{-1}(U)$ in every source model.
We then compute $v_S(\theta_U)$ and apply the result to $U=V(p)$.

\subsection{Formulas for Admissible Sets}\label{sec:formulas}

We shall use one disjunct $\lambda_z$ for each $z\in U$.
We need $\lambda_z$ to hold at $w$ whenever $h(w)=z$.
Do we need the converse?
If $z$ is ordinary, every successor of $z$ already belongs to $U$.
If $z=s_{i,J}$, then $U$ contains $e_{a_i}$ and all $s_{i,L}$ with $L\subseteq J$.
In either case we may allow $\lambda_z$ to hold when $h(w)$ is any of these points.

For $Y\subseteq K$ let $C(Y):=\bigwedge_{u\in K\setminus Y}\mu_u$.
By \eqref{eq:absence} and the definition of $h$,
$$\F_P,V',w\models C(Y)\iff\supp(h(w))\subseteq Y.$$
For an ordinary point this inclusion is all we need.
For a marked point of stage $i$ we also require $\xi_i$.
For $z\in W_K$ define
$$\lambda_z:=\begin{cases}
    C(Y) & \text{if }z=o_Y,\\
    \xi_i\wedge C(\dn d_{i,J}) & \text{if }z=s_{i,J}.
\end{cases}$$
For $U\subseteq W_K$ let
$$\theta_U:=\bigvee_{z\in U}\lambda_z.$$

\begin{lemma}\label{lem:formula}
    For every admissible $U\subseteq W_K$ and every source model $(\F_P,V')$,
    $$\sem{\theta_U}^{\F_P,V'}=h^{-1}(U).$$
\end{lemma}

\begin{proof}
    Fix $w\in W_P$ and let $X:=\supp(w)$.
    In this proof we evaluate formulas in $(\F_P,V')$.

    $(\supseteq)$ Suppose $h(w)\in U$.
    We have $w\models C(\supp(h(w)))$.
    If $h(w)=s_{i,J}$, then $w=s'_d$ for some $d$ active at $i$, so $w\models\xi_i$ as well.
    In either case $w\models\lambda_{h(w)}$, whence $w\models\theta_U$.

    $(\subseteq)$ Suppose $w\models\lambda_z$ for some $z\in U$.
    If $z=o_Y$, then $H(X)\subseteq Y$.
    Hence, $h(w)\in R_K(o_Y)\subseteq U$ by Definition~\ref{def:admissible}(a).

    Suppose $z=s_{i,J}$.
    Then $w\models\xi_i$ and $H(X)\subseteq\dn d_{i,J}$.
    If $|H_0(X)|\ge2$, Lemma~\ref{lem:colors}(1) implies that $w=s'_d$ for some $d$ active at $i$.
    Now $h(w)=s_{i,J_d}$ and
    $$J_d=H(X)\cap K_{i-1}\subseteq(\dn d_{i,J})\cap K_{i-1}=J.$$
    Thus, $h(w)\in U$ by Definition~\ref{def:admissible}(b).

    If $|H_0(X)|=1$, Lemma~\ref{lem:colors} gives $H_0(X)=\{a_i\}$.
    Every element of $K\setminus E$ has at least two vertices below it.
    Since $H(X)$ is a downset, $H(X)=\{a_i\}$.
    Hence, $h(w)=e_{a_i}\in U$, again by Definition~\ref{def:admissible}(b).
\end{proof}

\subsection{The Value at the Chosen Root}\label{sec:root}

Lemma~\ref{lem:formula} determines where $\theta_U$ holds in each source model.
We still need its value under $v_S$.
Using the source model from Lemma~\ref{lem:onto}, we shall see that only disjuncts indexed by roots can have value $1$.

\begin{lemma}\label{lem:root}
    For every admissible $U\subseteq W_K$,
    $$v_S(\theta_U)=1\iff x\in U.$$
\end{lemma}

\begin{proof}
    Choose a source with $H(P)=K$ by Lemma~\ref{lem:onto}.
    For each $u\in K$, \eqref{eq:absence} gives $\F_P,V',o'_P\not\models\mu_u$.
    Since $\mu_u$ is an implication, \eqref{eq:v} gives $v_S(\mu_u)=0$.
    Therefore,
    $$v_S(C(Y))=1\iff K\setminus Y=\varnothing\iff Y=K.$$
    In particular, $v_S(\lambda_{o_K})=1$, and $v_S(\lambda_z)=0$ whenever $z$ is not a root.

    Suppose first that $x=o_K$.
    Then $\gamma=\neg q_*$, so $v_S(\gamma)=0$ by Section~\ref{sec:colors}.
    Since $\gamma$ is a conjunct of each $\eta_i$, all the $\xi_i$ have value $0$.
    Thus, $o_K$ is the only $z$ with $v_S(\lambda_z)=1$.

    Now suppose $x=s_{m,K_{m-1}}$.
    Since $\gamma=\top$ and $q_m\in S$, we have $v_S(\eta_m)=1$.
    Moreover, $K_{m-1}\in\JJ_m$, so the disjunction defining $\xi_m$ contains the empty conjunction $C_{m-1}(K_{m-1})$.
    Hence, $v_S(\lambda_x)=v_S(\xi_m)=1$.
    The only roots are $o_K$ and $x$.
    By Definition~\ref{def:admissible}(a), $o_K\in U$ implies $x\in U$.
    Consequently,
    \begin{align*}
        v_S(\theta_U)=1
        &\iff o_K\in U\text{ or }x\in U\\
        &\iff x\in U.\qedhere
    \end{align*}
\end{proof}

\subsection{Verification of the Substitution Condition}\label{sec:verification}

We have determined the truth set of each replacement in every source model and its value under $v_S$.
We first extend the comparison between models from letters to arbitrary formulas.

\begin{proof}[Proof of Lemma~\ref{lem:representation}]
    Define the substitution $\sigma$ by
    $$\sigma p:=\theta_{V(p)}\qquad(p\in\Prop).$$
    For every source model $(\F_P,V')$ and every $w\in W_P$ we claim that
    \begin{equation}\label{eq:transfer}
        \F_P,V',w\models\sigma\varphi\iff\F_K,V,h(w)\models\varphi.
    \end{equation}
    We use induction on $\varphi$.
    For a letter $p$ the claim follows from Lemma~\ref{lem:formula} with $U=V(p)$.
    The cases of $\bot,\wedge,\vee$ follow directly from the truth conditions.

    Suppose \eqref{eq:transfer} holds for $\alpha$ and $\beta$.
    Let $D:=\sem{\alpha}^{\F_K,V}\setminus\sem{\beta}^{\F_K,V}$.
    By the induction hypothesis the points satisfying $\sigma\alpha$ and falsifying $\sigma\beta$ form precisely $h^{-1}(D)$.
    Hence,
    \begin{align*}
        \F_P,V',w\models\sigma(\alpha\to\beta)
        &\iff R_P(w)\cap h^{-1}(D)=\varnothing\\
        &\iff h[R_P(w)]\cap D=\varnothing\\
        &\iff R_K(h(w))\cap D=\varnothing &&\text{by Proposition~\ref{prop:bounded}}\\
        &\iff \F_K,V,h(w)\models\alpha\to\beta.
    \end{align*}
    This completes the induction.

    By \eqref{eq:transfer}, truth of $\varphi$ throughout the target implies $\sigma\varphi\in\Val$.
    Conversely, if $\varphi$ fails at a target point, Lemma~\ref{lem:onto} gives a source in which that point has a preimage.
    By \eqref{eq:transfer}, $\sigma\varphi$ fails at the preimage.
    Thus,
    $$\sigma\varphi\in\Val\iff\sem{\varphi}^{\F_K,V}=W_K.$$

    We can now compare $v_S$ with truth at $x$.
    For a letter $p$, Lemma~\ref{lem:root} gives
    $$v_S(\sigma p)=1\iff x\in V(p)\iff\F_K,V,x\models p.$$
    For an implication we have
    \begin{align*}
        v_S(\sigma(\alpha\to\beta))=1
        &\iff \sigma(\alpha\to\beta)\in\Val &&\text{by \eqref{eq:v}}\\
        &\iff \sem{\alpha\to\beta}^{\F_K,V}=W_K\\
        &\iff \F_K,V,x\models\alpha\to\beta.
    \end{align*}
    The last equivalence holds because $x$ is a root and truth of an implication persists.
    The clauses for $\bot,\wedge,\vee$ complete the proof by induction on $\varphi$.
\end{proof}

We can now use the substitution at a root where the antecedent is true and the consequent false.

\begin{proof}[Proof of Theorem~\ref{thm:main}]
    Conditions (i)--(iii) hold by definition.
    Section~\ref{sec:agreement} establishes the forward direction of (iv).
    For the converse, suppose $\varphi\to\psi\notin T_S$.
    By \eqref{eq:v} and Lemma~\ref{lem:components}(1) there is a model $(\F_K,V)$ with a root $x$ satisfying $\varphi$ and falsifying $\psi$.
    Applying Lemma~\ref{lem:representation} to this root gives a single substitution $\sigma$ such that
    $$\sigma\varphi\in T_S,\qquad\sigma\psi\notin T_S.$$
    This proves (iv) by contraposition.

    By construction, $T_S\cap\Prop=S$, and \eqref{eq:v} is independent of $S$.
    Distinct nonempty subsets of $\Prop$ therefore give $2^{\aleph_0}$ distinct solutions agreeing on every implication.
    Since $\Lang$ is countable, there are at most $2^{\aleph_0}$ solutions.
\end{proof}

We conclude the construction by computing the replacement for the letter in Example~\ref{ex:five}.

\begin{example}\label{ex:replacement}
    Choose the marked root $x=s$ of Example~\ref{ex:five}, so $V(p)=\{s,e_a\}$.
    Here $E=\{a,b\}$, $K=E\cup\{d_{1,E}\}$ and $\JJ_1=\{E\}$.
    Let $q:=q_1\in S$ and choose one additional letter $t$.
    Give an endpoint color $b$ if both $q$ and $t$ are false, and color $a$ otherwise.
    After omitting the empty disjunction we have $\chi_b=\neg q\wedge\neg t$.

    Let $d:=d_{1,E}$.
    Since $C_0(E)=C(K)=\top$, we may omit the redundant conjuncts $\top$ in the following calculation.
    \begin{align*}
        \sigma p&=\lambda_s\vee\lambda_{e_a}\\
        &=(\xi_1\wedge C(K))\vee C(\{a\})\\
        &=q\vee(\mu_b\wedge\mu_d),
    \end{align*}
    where $\mu_b=\neg(\neg q\wedge\neg t)$ and $\mu_d=q\to(\mu_a\vee\mu_b)$.
    Since $q\in S$, we have $v_S(\sigma p)=1$.
    In a one-point model with $q,t$ both false, $\mu_b$ and $\sigma p$ are false.
    Hence, $v_S(\sigma(\top\to p))=0$ by \eqref{eq:v}.
    The substitution reproduces the two truth values at $s$ even if $p\notin S$.
\end{example}

\section{Persistent Valuations and Medvedev Logic}\label{sec:stable}
In Example~\ref{ex:replacement}, the substitution preserved the difference between $p$ and $\top\to p$.
What happens if we replace each letter $p$ in $\varphi$ by $\top\to p$ before testing membership in $T_S$?
Write $\varphi^\circ$ for the resulting formula.
The truth set of $\top\to p$ is persistent and equals $V(p)$ whenever $V(p)$ is persistent.

A valuation is \textit{persistent} if $V(p)$ is persistent for every letter $p$.
For a finite nonempty set $E$, the \textit{Medvedev frame} $\M_E$ consists of the nonempty subsets of $E$ ordered by reverse inclusion.
Let $\ML$ be the set of formulas true at every point of every $\M_E$ under every persistent valuation.

\begin{proposition}\label{prop:med}
    For every nonempty $S\subseteq\Prop$ and every $\varphi\in\Lang$,
    $$\varphi^\circ\in T_S\iff\varphi\in\ML.$$
\end{proposition}

\begin{proof}
    First, $\varphi^\circ\in T_S$ iff $\varphi^\circ\in\Val$.
    Validity implies membership by Lemma~\ref{lem:agreement} applied to $\{\varphi^\circ\}$.
    For the converse use induction on $\varphi$.
    If $\varphi$ is a letter or an implication, then $\varphi^\circ$ is an implication and \eqref{eq:v} applies.
    The remaining cases follow from (i)--(iii).

    For each model $(\F_K,V)$ define $V^\circ(p):=\sem{\top\to p}^{\F_K,V}$.
    Every $V^\circ$ is persistent.
    Conversely, if $V$ is persistent, then $V$ is admissible and $V^\circ=V$.
    By the substitution calculation in Lemma~\ref{lem:truth}(1),
    $$\sem{\varphi^\circ}^{\F_K,V}=\sem{\varphi}^{\F_K,V^\circ}.$$
    Thus, $\varphi^\circ\in\Val$ iff $\varphi$ holds on every $\F_K$ under all persistent valuations.

    Under a persistent valuation two points with the same support agree on all letters, since each accesses the other.
    Identifying points of equal support gives the frame $(\Idl^+(K),\supseteq)$.
    Indeed, for $f(w):=\supp(w)$,
    $$f[R_K(w)]=\{Y\in\Idl^+(K)\mid Y\subseteq f(w)\},$$
    since every such $Y$ is the support of $o_Y$.
    Every persistent valuation on $\F_K$ therefore induces a persistent valuation on this frame, and conversely every persistent valuation on the latter pulls back along $f$.
    The induction in \eqref{eq:transfer} shows that corresponding points agree on every formula.

    When $K=E$ is an antichain, $(\Idl^+(K),\supseteq)=\M_E$.
    Hence, validity on all these frames implies membership in $\ML$.
    Conversely, $(\Idl(K),\supseteq)$ is a finite distributive lattice with meet $\cup$, join $\cap$, and greatest element $\varnothing$.
    Removing its greatest element gives $(\Idl^+(K),\supseteq)$.
    By \textcite[Theorem~3.1]{Grilletti2022}, every formula in $\ML$ is valid on this frame under persistent valuations.
\end{proof}

Thus, $p\mapsto\top\to p$ recovers $\ML$ from every $T_S$.
For a marked root, we used $S\ne\varnothing$ to choose $q_m\in S$ in Section~\ref{sec:colors}, ensuring that $v_S(\eta_m)=1$ in Lemma~\ref{lem:root}.
Our solution to Problem~41 leaves open whether $\ML$ is the only solution containing no letters.
By Section~\ref{sec:solutions}, this is precisely the Friedman uniqueness problem.

\printbibliography
\end{document}